\documentclass[12pt]{elsarticle}
\usepackage{amsmath,amssymb,amsthm}

\usepackage{orcidlink}
\usepackage{bbm}
\usepackage{enumerate}
\usepackage{tikz}
\usepackage{tikz-cd}
\usepackage{hyperref}
\usepackage{geometry}
\theoremstyle{plain}

\usepackage{microtype}

  \newtheorem{thm}{Theorem}[section]
  \newtheorem{cor}[thm]{Corollary}
  \newtheorem{lem}[thm]{Lemma}
  \newtheorem{prop}[thm]{Proposition}
  \newtheorem{exmp}[thm]{Example}
  \newtheorem{rem}[thm]{Remark}
  
  \newtheorem{defn}[thm]{Definition}

\newcommand{\da}{\downarrow \hspace{-2pt}}

\newcommand{\ua}{\uparrow \hspace{-2pt}}

\newcommand{\Cl}{\operatorname{cl}}

\newcommand{\UUa}[0]{\makebox[1ex][l]{\lower.15ex
                                 \hbox{$\uparrow$}}\kern-1ex\lower-.15ex
                                 \hbox{$\uparrow$}}

\newcommand{\DDa}[0]{\makebox[1ex][l]{\lower.15ex
                                 \hbox{$\downarrow$}}\kern-1ex\lower-.15ex
                                 \hbox{$\downarrow$}}

\newcommand{\cC}{\mathcal C}

\begin{document}
\begin{frontmatter}
\title{On the extended Hoare Power Spaces of LCS-Complete and Domain-Complete Spaces\tnoteref{t1}}
\tnotetext[t1]{Research supported by NSF of China (Nos. 12471439, 12231007).}

\author[add1]{Hui Kou}
\ead{kouhui@scu.edu.cn}
\author[add1]{Zhenchao Lyu\orcidlink{0000-0003-2685-1180}\corref{cor}}
\ead{zhenchaolyu@scu.edu.cn}
\cortext[cor]{Corresponding author}
\author[add1]{Weiyu Yang}
\ead{scuyangweiyu@163.com}

\address[add1]{School of Mathematics, Sichuan University, Chengdu 610064, China}

\begin{abstract}
For a $T_0$ space $X$, let $\mathcal{C}(X)$ denote the lattice of all closed subsets of $X$ ordered by inclusion equipped  with the lower Vietoris topology. The resulting space
 is also called the extended Hoare power space of $X$.
The subspace consisting of nonempty closed subsets is called the Hoare power space of $X$.
 We investigate the preservation of LCS-completeness and domain-completeness under the extended Hoare power construction. 
We first establish a stratified space construction for decreasing sequences of locally compact sober subspaces and use it to prove that $\mathcal{C}(X)$ is LCS-complete whenever $X$ is LCS-complete. We then develop a corresponding construction based on compatible Scott-continuous idempotent maps on a continuous dcpo. As an application, we prove that 
$\mathcal{C}(X)$ is domain-complete whenever $X$ is domain-complete. 
Finally we obtain that the Hoare power space of an LCS-complete (respectively, domain-complete) space is again LCS-complete (respectively, domain-complete).


  \vskip 2mm
  

  \vskip 2mm


\end{abstract}

\end{frontmatter}

\section{Introduction}
Domain theory, initiated by Dana Scott as a mathematical foundation for denotational semantics, provides ordered structures in which recursive definitions and approximation processes can be interpreted \cite{AJ94, CON03}.
Powerdomain constructions play an important role in domain theory, providing mathematical models for nondeterministic computation. Among the standard powerdomain constructions, the Hoare, Smyth and Plotkin powerdomains describe different aspects of nondeterministic behavior \cite{Plotkin1976, Plotkin1982, Smyth1978}.



For a $T_0$ space $X$, let $\mathcal{C}(X)$ denote the lattice of all closed subsets of $X$,  partially ordered by inclusion and endowed with the lower Vietoris topology.
The resulting space $\mathcal{C}(X)$ is called the extended Hoare power space of $X$; when restricted to nonempty closed subsets, it is simply called the Hoare power space of $X$.
It is therefore natural to investigate which topological properties are preserved under the Hoare power construction.
Schalk proved that the extended Hoare power space of an arbitrary topological space is sober, and that it is locally compact whenever the topological space is locally compact \cite{Schalk1993}.
 $\mathcal{C}(X)$ is stably compact if  $X$ is core-compact, for example, see \cite{Goubault2015}.
De Brecht and Kawai proved that
 $\mathcal{C}(X)$ is quasi-Polish if $X$ is quasi-Polish
 \cite{deBrechtKawai2019}. 
Chen, Kou and Lyu gave a partial affirmative answer
to the question of whether consonance is preserved
under the Hoare power space construction \cite{ChenLyuKou2022}.
More recently,
Xu proved that if $X$ is core-compact, then its Hoare power space is Wilker \cite{Xu2026}.
These results demonstrate that the Hoare power construction preserves several important topological properties under suitable assumptions on the underlying space.

A domain-complete space is a space homeomorphic to a $G_\delta$ subspace of a continuous dcpo equipped with the Scott topology, whereas an LCS-complete space is a space homeomorphic to a $G_\delta$ subspace of a locally compact sober space.
These notions were introduced by de Brecht, Goubault-Larrecq, Jia and Lyu in
 \cite{LCScomplete2019} as generalizations of
 quasi-Polish spaces.  
They showed that LCS-complete spaces are sober, Wilker, consonant, compactly Choquet-complete and completely Baire. An interesting application is that continuous valuations extend to measures on LCS-complete spaces.
Moreover, for countably based $T_0$ spaces, the following properties are equivalent: LCS-completeness, domain-completeness, quasi-Polishness \cite[Theorem 9.5]{LCScomplete2019}.
Combining this characterization with the preservation theorem for quasi-Polish spaces established by de Brecht and Kawai \cite[Theorem 3.5]{deBrechtKawai2019}, the extended Hoare power space of every countably based LCS-complete space is again LCS-complete. The analogous conclusion holds for countably based domain-complete spaces. 
However, 
this result relies on the countably based assumption.
Without the countably based assumption, the equivalence with quasi-Polishness is no longer available, and the preceding results do not settle the corresponding preservation question.
This motivates the main question of this paper: if $X$ is an LCS-complete space (respectively, a domain-complete space), is 
$\mathcal{C}(X)$ LCS-complete (respectively, domain-complete)?

In this paper, we give affirmative answers to both preservation questions. For the LCS-complete case, we establish a stratified space construction which shows that the intersection of a decreasing sequence of locally compact sober subspaces is LCS-complete. We apply this construction to a suitable sequence of Hoare power spaces and obtain the desired preservation theorem. For the domain-complete case, we develop an analogous construction using compatible Scott-continuous idempotent maps on a continuous dcpo. The resulting fixed point construction enables us to establish the corresponding preservation theorem for domain-complete spaces.

{\it{Outline}}. In Section 2, 
we recall some preliminaries on domain theory, topology and the lower Vietoris topology.
In Section 3, we establish a stratified space construction and apply it to prove that the extended Hoare power space of an LCS-complete space is again LCS-complete. 
In Section 4, we develop a fixed-point construction on continuous dcpos and use it to prove the corresponding preservation theorem for domain-complete spaces.

\section{Preliminaries}

We assume some basic knowledge of domain theory and topology, as in, e.g., \cite{AJ94,CON03,GAU2013}.

A nonempty set $P$ endowed with a partial order $\leq$  is called a \emph{poset}. For $A\subseteq P$, we set $\da A=\{x\in P: \exists a\in A,  \ x\leq a\}$,\ $\ua A =\{x\in P: \exists a\in A, \ a\leq x\}$.\ A subset $A$ is called a lower set if $A=\downarrow A$, and an upper set if $A=\uparrow A$. For an element $a\in P$, we use $\da a$ or $\ua a$ instead of $\da\{a\}$ or $\ua \{a\}$, respectively.
A nonempty subset $D$ of $P$ is \emph{directed} if every two elements of $D$ have an upper bound in $D$. A poset $P$ is called a \emph{directed complete} poset (\emph{dcpo} for short) if every directed subset of $P$ has a supremum. A poset $P$ is called a \emph{complete lattice} if every subset of $P$ has a supremum and an infimum.

For a dcpo $P$ and elements $x,y\in P$,
we say that $x$ is \emph{way-below} $y$, written
$x\ll y$, if for every directed subset
$D\subseteq P$ with $y\leq\bigvee D$,
there exists $d\in D$ such that $x\leq d$.
$P$ is called a \emph{continuous domain} if $\{x\in P:x\ll y\}$ is directed for each $y\in P$ and $\bigvee \{x\in P:x\ll y\}=y$. A complete lattice is called a \emph{continuous lattice} if it is a continuous domain.

Let  $P$ and $Q$ be dcpos. A map 
$f \colon P\rightarrow Q$ is called \emph{Scott continuous} if it is monotone and preserves all directed suprema. 
A \emph{fixed point} of $f$ is an element $x\in P$ such that $f(x)=x$.
A subset $U \subseteq P$ is called \emph{Scott open} if it is an upper set and if $\bigvee D\in U$ for any directed subset $D \subseteq P$, then there is some $d\in D\cap U$. 
A subset \(A\subseteq P\) is called \emph{Scott closed} if it is a lower set and, whenever \(D\subseteq A\) is directed, one has \(\bigvee D\in A\).
The set of all Scott open subsets of $P$ forms a topology, which is called the \emph{Scott topology}.
Generally we use $\sigma(P)$ to denote Scott topology on $P$, and $\Sigma P=(P,\sigma(P))$ is called the \emph{Scott space} of $P$.
The set of all Scott closed subsets of $P$ is denoted by $\Gamma(P)$.
$P$ is called a \emph{retract} of $Q$ if there are two Scott continuous maps $e\colon P\rightarrow Q$ and $s\colon Q\rightarrow P$ such that $s\circ e=\operatorname{id}_P$.

Throughout this paper, all topological spaces are assumed to be $T_0$. For a topological space $X$, its topology is denoted by $\mathcal{O}(X)$ or $\tau$. 
The partial order $\leq$ defined on $X$ by $x\leq y \Leftrightarrow  x\in \overline{\{y\}}$
is called the \emph{specialization order}, where $\overline{\{y\}}$ is the closure of $\{y\}$.
A nonempty subset $A$ of $X$ is \emph{irreducible} if, for any closed sets $C_1,C_2\subseteq X$, the inclusion $A\subseteq C_1\cup C_2$ implies $A\subseteq C_1$ or $A\subseteq C_2$.
The space $X$ is \emph{sober} if every irreducible closed subset is the closure of a unique point.

A subset of a $T_0$ space $X$ is \emph{saturated} if it is the intersection of all open sets containing it.
The space $X$ is called \emph{locally compact} if for every $x \in X$ and every open neighborhood $U$ of $x$, there is a compact saturated subset $K$ of $X$ such that $x \in \operatorname{int}K \subseteq K \subseteq U$. 
$X$ is called a
\emph{$c$-space} if for every $x \in X$ and every open neighborhood $U$ of $x$, there is a point $y \in U$ such that $x \in \operatorname{int}(\ua y)
\subseteq \ua y \subseteq U$.
 $X$ is called \emph{Baire} if
every countable intersection of 
dense open subsets of $X$ is dense
in $X$.
$X$ is called \emph{completely Baire} if all its closed subspaces are Baire.

A $G_{\delta}$ subset of a topological space $Y$ is the intersection of a countable family $(U_n)_{n \in \mathbb{N}}$ of open subsets of $Y$. We may assume that the family is descending. The definitions of LCS-complete spaces and domain-complete spaces are as follows.

\begin{defn} \rm\cite{LCScomplete2019}
A topological space $X$ is called
domain-complete if it is homeomorphic to
a $G_\delta$ subspace of a continuous dcpo,
equipped with its Scott topology.
A topological space $X$ is called
LCS-complete if it is homeomorphic to
a $G_\delta$ subspace of a locally compact
sober space.
\end{defn}

Let $\mathcal{C}(X)$ be the set of all closed subsets of $X$, ordered by inclusion.
For $U \in \mathcal{O}(X)$, 
define $\Diamond U=\{F \in \mathcal{C}(X): F \cap U \neq \varnothing \}$.
The lower Vietoris topology on 
$\mathcal{C}(X)$ is the topology 
generated by the family
$\{\Diamond U: U \in \mathcal{O}(X) \}$
as a subbase.
The resulting space is called the extended Hoare power space of $X$; when restricted to nonempty closed subsets, it is called the Hoare power space of $X$
\cite{Schalk1993}.


\begin{prop} \label{prop:Hoare is sober lc}

\begin{enumerate}
\item [(1)] {\rm\cite{Schalk1993}} 
For every space $Y$,  $\mathcal{C}(Y)$ is  sober. 
\item [(2)] {\rm\cite{Goubault2015}}
If $Y$ is locally compact, then $\mathcal{C}(Y)$ is locally compact.
\end{enumerate}	
\end{prop}

We next record the behavior of the extended Hoare power space under passage to a subspace.

\begin{lem}\label{lem:closure-embedding}
Let $E$ be a subspace of a space $Y$. The map $j_E:\cC(E) \longrightarrow \cC(Y)$ 
defined by $j_E(A)=\Cl_Y(A)$
is a topological embedding, with image
$\operatorname{Im}(j_E)=\{F\in \cC(Y):F=\Cl_Y(F\cap E) \}$.
\end{lem}

\begin{proof}
We first verify
$\operatorname{Im}(j_E)=
\{F\in \cC(Y):F=\Cl_Y(F\cap E) \}$.
If $F=j_E(A)$ for some $A \in \cC(E)$, then $F\cap E=A$, so $F=\Cl_Y(F\cap E)$. Conversely, suppose that $F = \Cl_Y(F\cap E)$.
Since $F \cap E \in \cC(E)$, we have $j_E(F\cap E)=\Cl_Y(F \cap E)=F$.

If $A \in \cC(E)$, then $\Cl_Y(A)\cap E=A$, and hence $j_E$ is injective. For every open set $U\subseteq Y$, we claim that 
$j_E^{-1}(\Diamond U)=
\Diamond (U \cap E)$.
For any $A \in j_E^{-1} (\Diamond U)$, $\Cl_Y (A) \cap U \neq \varnothing \iff
 A \cap U \neq \varnothing \iff 
 A \cap U \cap E \neq \varnothing$, which means $A \in \Diamond(U \cap E)$. Hence $j_E$ is continuous. 
It remains to show that the inverse map 
$j_E^{-1}: \operatorname{Im}(j_E)    \rightarrow \mathcal{C}(E)$ is continuous.
Let $V= U \cap E$ be open in $E$, where $U$ is open in $Y$. For every $F \in \operatorname{Im}(j_E)$, the equality 
$F= \Cl_Y(F\cap E)$ and the openness of $U$ imply that 
$F\cap U\neq\varnothing
\iff
F\cap E\cap U\neq\varnothing$.
Consequently,
$(j_E^{-1})^{-1}(\Diamond V)
=\operatorname{Im}(j_E)\cap\Diamond U$,
which is open in $\operatorname{Im}(j_E)$. Thus $j_E^{-1}$ is continuous, and $j_E$ is a topological embedding.
\end{proof}

The following lemma describes how the canonical embeddings behave under countable intersections of open subspaces.

\begin{lem} \label{lem:baire-image}
Let $Y$ be a completely Baire space,
and let $(U_n)_{n\in \mathbb{N}}$ be a sequence of open
subsets of $Y$. Let $X = \bigcap_{n \in \mathbb{N}}U_n$. Then 
$j_X \bigl(\cC(X) \bigr)= 
\bigcap_{n\in \mathbb{N}} \operatorname{Im}(j_{U_n})$ as subspaces of $\cC(Y)$.
\end{lem}

\begin{proof}
Let $F=\Cl_Y(A)$ for some $A \in \cC(X)$.  For each $n \in \mathbb{N}$, we have
$A\subseteq F\cap U_n\subseteq F$,
so $F=\Cl_Y(A) \subseteq 
\Cl_Y(F\cap U_n) \subseteq 
\Cl_Y(F) = F  $, 
which implies $F = \Cl_Y(F \cap U_n)$.
Hence $F \in \operatorname{Im}(j_{U_n})$ for all $n \in \mathbb{N}$.

Conversely, let 
$F\in\bigcap_{n \in \mathbb{N}}
\operatorname{Im}(j_{U_n})$. 
Then for every $n \in \mathbb{N}$, 
$F = \Cl_Y(F \cap U_n)$. 
By the subspace closure formula, 
$\Cl_F(F \cap U_n)=
\Cl_Y(F \cap U_n) \cap F = F$, 
so
$ F\cap U_n$ is open and
dense in the closed subspace $F$.
Since $Y$ is completely Baire, the closed
subspace $F$ is a Baire space.
Note that 
 $F\cap X=\bigcap_{n\in \mathbb{N}}
 (F\cap U_n)$, 
 which is a countable intersection of open dense subsets of $F$, hence dense in $F$. Thus $F=\Cl_Y(F\cap X)$. Since $F\cap X$ is closed
in $X$, we conclude that 
$F \in \operatorname{Im}(j_X)$. 

By Lemma \ref{lem:closure-embedding}, $j_X$ is a homeomorphism from $\mathcal C(X)$ onto its image. 
Thus the equality above is also an equality of subspaces equipped with their respective subspace topologies.
\end{proof}

The proof of Lemma \ref{lem:baire-image} uses a density argument similar to that in \cite[Proposition 3.4]{deBrechtKawai2019}. 
The latter result concerns $G_\delta$ subsets of countably based completely Baire spaces, whereas Lemma \ref{lem:baire-image} does not require the ambient space to have a countable base.
The following example shows that the completely Baire assumption in 
Lemma \ref{lem:baire-image} cannot be
omitted.

\begin{exmp}
Let  $\mathbb{Q}$ denote the rational line equipped with its usual Euclidean topology. It is well known that $\mathbb{Q}$ is not a Baire space, and hence not completely Baire.
Enumerate $\mathbb{Q} = \{q_0, q_1, q_2, \dots\}$ and set $U_n = \mathbb{Q} \setminus \{q_0, q_1, \dots, q_n\}$ for each $n\in\mathbb{N}$. Then each $U_n$ is open and dense in $\mathbb{Q}$, and $\bigcap_{n\in\mathbb{N}} U_n = \varnothing$. The closed set $F = \mathbb{Q}$ belongs to $\operatorname{Im}(j_{U_n})$ for every $n$, since
$\operatorname{cl}_\mathbb{Q}(F \cap U_n) = \operatorname{cl}_\mathbb{Q}(U_n) = \mathbb{Q} = F$.
However, $\operatorname{Im}(j_\varnothing) = \{\varnothing\}$ and hence $F \notin \operatorname{Im}(j_\varnothing)$. 
\end{exmp}

\section{Preservation of LCS-completeness}

We begin with a construction that will be used to establish the 
preservation of LCS-completeness under the extended Hoare power construction. The following lemma shows that the intersection of a decreasing sequence of locally compact sober subspaces is LCS-complete.

\begin{lem} \label{countable intersection LCS}
Let
 $ S_0\supseteq S_1\supseteq S_2\supseteq \cdots $
be a decreasing sequence of subspaces of $S_0$. If every $S_n$ is locally compact and sober, then $S_\infty=\bigcap_{n\in \mathbb{N}}S_n$, with its subspace
topology, is LCS-complete.
\end{lem}

\begin{proof}
Let $\Omega=\mathbb{N} \cup\{\infty\}$, ordered by
$0<1<\cdots<\infty$, and equipped with the Scott topology. 
Its nonempty
Scott-open subsets are precisely
 $\uparrow n , n\in \mathbb{N}$.
In particular, 
$\{\infty\}=\bigcap_{n \in \mathbb{N}} \uparrow n$ is a $G_\delta$ subset of $\Omega$, but it is not open in $\Omega$.

Consider the following subspace of $S_0\times\Sigma\Omega$ :
$$Z=\bigcup_{n\in \mathbb{N}} \bigl(S_n\times\{n\}\bigr)
     \;\cup\;\bigl(S_\infty\times\{\infty\}\bigr).$$

\textbf{Claim 1.} The space $Z$ is locally compact.

Let $(x,k)\in Z$ and let
 $U=(O \times \uparrow n)\cap Z$
be a basic open neighborhood, where $O$ is open in $S_0$ and $n\leq k$.
Then $x\in S_n$. Since $S_n$ is locally compact, there exist an open subset $V$ of $S_n$ and a compact
saturated subset $K$ of $S_n$ such that
 $x\in V\subseteq K\subseteq O\cap S_n$.
By the definition of the subspace topology, there exists an open subset
$\widetilde V\subseteq S_0$ such that $V=\widetilde V\cap S_n$. 
Since $K\times\{n\}$ is compact
in $S_n \times \{n\}$, it follows 
that $K\times\{n\}$ is compact
in $Z$.

Let $Q=\uparrow_Z(K\times\{n\})$. We conclude that $Q = \{(y,m)\in Z:m\geq n,\ y\in K\}$.
Indeed, suppose $z\in K$, $z\leq y$ and $(y,m)\in Z$ 
with $m\geq n$. 
Then $y\in S_n$, and $y\in K$ by the saturation of $K$. 
The converse
inclusion follows
from $(y,n)\leq(y,m)$. 
Moreover, $Q$ is compact. 
Indeed, let $\mathcal{U}$ be an open cover of $Q$. Since $K\times\{n\}$ is compact, there exists
a finite subfamily $\mathcal{U}_0 \subseteq \mathcal{U}$
that covers $K\times\{n\}$.
The union $\bigcup\mathcal U_0$ is an open
upper set containing $K\times\{n\}$.
Hence
$Q=\uparrow_Z(K\times\{n\})
\subseteq\bigcup\mathcal U_0$.
Thus $\mathcal U_0$ covers $Q$, and $Q$ is compact.
Thus 
 $(x,k)\in(\widetilde V\times \ua n)\cap Z
 \subseteq Q\subseteq U$.
Hence $Z$ is locally compact.

\textbf{Claim 2.} The space $Z$ is sober.

It is clear that $Z$ is $T_0$. Let $A$ be a nonempty irreducible closed subset of
$Z$, and let $p:Z\to S_0$ be the  projection map. 
Since $p$ is continuous and $A$ is irreducible, $p(A)$ is irreducible.
By the sobriety of $S_0$, there exists a unique $x\in S_0$ such
that
 $\Cl_{S_0}p(A)=\Cl_{S_0}{\{x\}}$.
Set
$$ k=\sup\{m\in\Omega:(y,m)\in A\text{ for some }y\}.$$
For every  $n\leq k$, 
let $A_n=A\cap(S_0\times \ua n)$.
Each $A_n$ is nonempty.
 Indeed,
if $k \in \mathbb{N}$, then there exists $(y,k) \in A$, so $(y,k) \in A_n$ for all $n \leq k$; 
if $k = \infty $, then for every $n \in \mathbb{N}$, we can choose some $(y,m) \in A$ with $m \geq n$, so $(y,m) \in A_n$.
Because $A_n$ is a nonempty relatively open subset of the
irreducible space $A$, it is irreducible and dense in $A$. 
As $p$ is continuous, 
 $\Cl_{S_0}{p(A_n)}
 =\Cl_{S_0}{p(A)}
 =\Cl_{S_0}{\{x\}}$.
Since $p(A_n)\subseteq S_n$, the sobriety of $S_n$ yields a unique point $x_n\in S_n$ such that 
 $\Cl_{S_n}{p(A_n)}=\Cl_{S_n}{\{x_n\}}$.
Taking closures in $S_0$, we obtain
 $$\Cl_{S_0}{\{x_n\}}=\Cl_{S_0}p(A_n)=\Cl_{S_0}{\{x\}}.$$
 As $S_0$ is $T_0$, it follows that $x_n=x$. 
Consequently, 
 $x\in S_n$ for all $n\leq k$.
If $k \in \mathbb{N}$, this gives $x\in S_k$; if $k=\infty$, this gives
$x\in S_{\infty}$. In either case $(x,k)\in Z$.

We prove $A = \da_{Z} (x,k)$.
We first show that $(x,k)\in A$.
Since $A$ is closed, it suffices to show that
every basic open neighborhood
$(O\times\uparrow n)\cap Z$ of $(x,k)$
intersects $A$.
By the equality $\Cl_{S_0}{p(A_n)}
 =\Cl_{S_0}{p(A)}
 =\Cl_{S_0}{\{x\}}$, we have
 $O \cap p(A_n) \neq \varnothing$.
 Thus there exist $(y,m) \in A_n$ such that $y \in O$.
 Moreover, 
 since $A_n \subseteq S_0 \times \ua n$, we have $m \in \ua n$. 
 Therefore
 $(y,m) \in (O \times \ua n) \cap Z \cap A_n \subseteq
(O \times \ua n) \cap Z \cap A$. Hence $(x,k)\in A$.
For the reverse inclusion, take any $(y,m)\in A$.
Then  $y\leq x$
follows from  $\Cl_{S_0}p(A)=\Cl_{S_0}\{x\}$,  and $m\leq k$ by the definition of $k$. This means 
$(y,m) \in \da_Z (x,k)$.
Combining these two inclusions, we obtain $A = \da_{Z} (x,k)$.

Hence $Z$ is sober.

\textbf{Claim 3.} The subspace $S_\infty\times\{\infty\}$ is a $G_{\delta}$ subset of $Z$.

It is clear that 
 $S_\infty\times\{\infty\}
=\bigcap_{n\in \mathbb{N}}\bigl((S_0\times 
\ua n)\cap Z\bigr)$.
Since each $(S_0\times \ua n)
\cap Z$ is open in $Z$, $(S_\infty \times \{\infty\})$ is a countable intersection of open subsets of $Z$. 

By Claims 1--3 and the homeomorphism $S_{\infty} \times \{\infty\} \cong S_{\infty}$, $S_{\infty}$ is LCS-complete.
\end{proof}

We now apply Lemma \ref{countable intersection LCS} to the extended Hoare power spaces associated with a $G_\delta$-representation of an LCS-complete space. The main idea is to construct a decreasing sequence of locally compact sober subspaces of a suitable hyperspace and identify its intersection with the Hoare power space of the original space. This leads to the following preservation theorem.

\begin{thm} \label{thm:lcs-preservation}
If $X$ is LCS-complete, then 
$\mathcal{C}(X)$ is LCS-complete.
\end{thm}

\begin{proof}
Since $X$ is LCS-complete, it can be embedded as a $G_\delta$-subspace of some locally compact sober space
$Y$. Fix a decreasing sequence
 $Y=U_0\supseteq U_1\supseteq U_2\supseteq\cdots$ of open subsets of $Y$
such that
$X=\bigcap_{n \in \mathbb{N}}U_n$.

For each $n \in \mathbb{N}$, let
 $ S_n=\{F\in \cC(Y):F=\Cl_Y(F\cap U_n)\}$.  
By Lemma \ref{lem:closure-embedding}, $S_n = \operatorname{Im}(j_{U_n})$, 
where
$j_{U_n}:\mathcal C(U_n)\to\mathcal C(Y)$
is a topological embedding.
Hence $S_n$ is homeomorphic to $\mathcal C(U_n)$.
Since $U_n$ is open in the locally compact sober space $Y$, it is itself locally compact and sober. By Proposition \ref{prop:Hoare is sober lc}, $\mathcal{C}(U_n)$ is locally compact and sober, and therefore so is $S_n$.

Since $U_0=Y$, we have 
$S_0=\mathcal C(Y)$. Moreover,  $S_{n+1}\subseteq S_n$ for every $n\in\mathbb N$.
Indeed, 
if $F=\Cl_{Y}(F\cap U_{n+1})$, then from
$F\cap U_{n+1}\subseteq F\cap U_n\subseteq F$ we obtain
$F=\Cl_Y(F\cap U_n)$.
Every closed subspace of $Y$ is locally compact and sober, and hence is a Baire space. It follows that $Y$ is completely Baire, and
Lemma~\ref{lem:baire-image} yields
 $\mathcal{C}(X) \cong 
 \bigcap_{n\in \mathbb{N}}S_n$.
By Lemma \ref{countable intersection LCS}, $\mathcal{C}(X)$ is LCS-complete.
\end{proof}

\begin{rem}
The proof of Theorem 
\textup{\ref{thm:lcs-preservation}}
provides an explicit $G_\delta$-representation of the extended Hoare power space in a locally compact sober space. More precisely, the stratified space constructed in Lemma \textup{\ref{countable intersection LCS}}
serves as an ambient space for the required embedding. This construction also explains why the canonical embedding into the hyperspace of the original ambient space is not sufficient in general, as we shall see below.
\end{rem}

One might naturally expect that the canonical embedding $j_E$ would provide the required $G_\delta$-representation directly. However, the following proposition shows that this approach encounters an obstruction in the lower Vietoris topology.

\begin{prop}
\label{prop:empty-obstruction}
Let $Y$ be a topological space. If $\mathcal{B} \subseteq \mathcal{C}(Y)$ contains the empty set and is a $G_\delta$ subset of $\mathcal{C} (Y)$, then $\mathcal{B} = \mathcal{C}(Y)$.
 Consequently, the image of the canonical embedding $j_E:\cC(E) \to \cC(Y)$ is not a proper $G_\delta$ subspace.
\end{prop}

\begin{proof}
Write $\mathcal{B}= \bigcap_{n \in 
\mathbb{N}} \mathcal{U}_n$ with each $\mathcal{U}_n$ open in $\cC(Y)$. 
Since every nonempty finite intersection of subbasic open sets excludes $\varnothing$, the only open subset of $\mathcal C(Y)$ containing $\varnothing$ is $\mathcal C(Y)$ itself.
Thus each $\mathcal{U}_n$ coincides with $\cC(Y)$, and therefore $\mathcal{B}=\cC(Y)$.

Since $j_E(\varnothing) = \varnothing$, the image of $j_E$ always contains the empty closed set, so it cannot be a proper $G_\delta$ subspace of $\mathcal{C}(Y)$.
\end{proof}

The following simple example illustrates that the obstruction described in Proposition \ref{prop:empty-obstruction} can occur even for a finite discrete space.

\begin{exmp}

Let $Y=\{0,1\}$ be discrete and 
$E=\{0\}$. The image of $\cC(E)$ in $\cC(Y)$ is the proper subspace $\{\varnothing,\{0\}\}$. It is not a $G_\delta$ subset of $\cC(Y)$ by Proposition \textup{\ref{prop:empty-obstruction}}, even though $E$ is both open and closed in $Y$. 
Both $\mathcal{C}(E)$ and $\mathcal{C}(Y)$ are nevertheless locally compact and sober.
This shows that the obstruction lies in the choice of embedding, not in the LCS-completeness of the hyperspaces themselves.
\end{exmp}

Finally, we consider the Hoare power space. Observe that $\mathcal{C}(X) \setminus 
\{ \varnothing \}$ is an open subspace of $\mathcal{C}(X)$ with respect to the lower Vietoris topology, since
$\mathcal{C}(X) \setminus 
\{ \varnothing \}
=\bigcup_{U\in\mathcal O(X)}\Diamond U$.
Since every open subspace of an LCS-complete space is again LCS-complete, Theorem \ref{thm:lcs-preservation} yields the following corollary.

\begin{cor}
If $X$ is LCS-complete, then $\cC(X) 
\setminus \{ \varnothing \} $  equipped with the lower Vietoris topology is LCS-complete.
\end{cor}

\section{Preservation of domain-completeness}

In this section, we establish the preservation of domain-completeness under the extended Hoare power construction. The argument is analogous to that in Section 3, but requires an additional order-theoretic construction in the setting of continuous dcpos.

We first recall a standard fixed point result for Scott-continuous idempotent maps, which will be used in the construction below.

\begin{lem} {\rm\cite{AJ94} } \label{lem:fixed-point}
Let $P$ be a dcpo and let $r:P\to P$ be a Scott-continuous idempotent map. 
Then the fixed point set $\operatorname{Fix}(r)$, equipped with the inherited order, is a retract of $P$ via Scott continuous maps. 
Moreover, 
if $P$ is continuous, then $\operatorname{Fix}(r)$ is continuous.
\end{lem}

We recall a classical characterization of continuous dcpos in terms of sober $c$-spaces.

\begin{prop} 
{\rm\cite[Proposition 8.3.36]{GAU2013} }
\label{sober c-space}
The sober $c$-spaces are exactly the continuous dcpos with their Scott topology. The way-below relation is defined by $x \ll y$ 
iff $y \in \operatorname{int}(\ua x)$.
\end{prop}


The preceding characterization allows us to establish domain-completeness by constructing an appropriate $c$-space. 
The following lemma shows that the intersection of the fixed point sets of a compatible sequence of Scott continuous idempotent maps on a continuous dcpo is domain-complete.

\begin{lem}
\label{countable intersection domain-complete}
Let $P$ be a continuous dcpo, and let $(r_n)_{n\in\mathbb{N}}$ be a sequence of Scott-continuous maps $r_n \colon P \to P$ satisfying
$$r_0=\operatorname{id}_P, \quad 
r_n \circ r_n =r_n, \quad 
r_n \leq \operatorname{id}_P, \quad
r_n \circ r_m=r_m \circ r_n=r_m (n\leq m).$$
Here $r_n \leq \operatorname{id}_P$ means that
$r_n(x)\leq x$ for every $x\in P$.
Define $S_n=\operatorname{Fix}(r_n)$ and $S_\infty=
\bigcap_{n \in \mathbb{N}} S_n$, 
each equipped with the subspace topology inherited from $\Sigma P$. Then $S_\infty$ is domain-complete.
\end{lem}

\begin{proof}
The compatibility equations imply $S_{n+1}\subseteq S_n$. By Lemma~\ref{lem:fixed-point}, each $S_n$ is a continuous dcpo with its Scott topology, and hence locally compact and sober. 
Let $Z$ be the stratified space constructed from the decreasing sequence $(S_n)_{n \in \mathbb{N}}$ as in the proof of Lemma \ref{countable intersection LCS}:
$$Z=\bigcup_{n\in \mathbb{N}}(S_n\times\{n\})\;\cup\;(S_\infty\times\{\infty\})$$
endowed with the subspace topology of $\Sigma P \times \Sigma \Omega$.
By the construction in the proof of Lemma \ref{countable intersection LCS}, $Z$ is locally compact and sober.
It remains to prove that $Z$ is a $c$-space. Once this has been established, Proposition \ref{sober c-space} will imply that $Z$ is a continuous dcpo equipped with the Scott topology.

Let $(x,k)\in Z$ and let $W$ be an open neighborhood of $(x,k)$. Choose a Scott open set 
$O \in \sigma(P)$ and an integer $n \in \mathbb{N}$ with $n\leq k$ such that
$(x,k)\in Z\cap(O\times \ua n)\subseteq W$.
By Lemma \ref{lem:fixed-point} and Proposition \ref{sober c-space}, $S_n$ is a $c$-space. Since $x\in S_k\subseteq S_n$, there exists $a\in S_n$ such that
$x \in \operatorname{int}_{S_n}(\uparrow_{S_n} a) \subseteq \uparrow_{S_n} a \subseteq O \cap S_n$.
Put $z = (a,n) \in Z$. Since $O$ is an upper set in $P$, it follows that 
$\uparrow_Z z \subseteq Z \cap (O \times \ua n) \subseteq W$.
We now verify that 
$(x,k) \in \operatorname{int}_Z 
(\uparrow_{Z} z)$.
By Lemma \ref{lem:fixed-point}, $r_n : P \to S_n$ is Scott continuous.
Hence the set
$V = Z \cap \big(r_n^{-1}(\operatorname{int}_{S_n}(\uparrow_{S_n} a)) \times \ua n\big)$
is open in $Z$. Since $r_n(x) = x$ and $x \in \operatorname{int}_{S_n}(\uparrow_{S_n} a)$, we have $(x,k) \in V$.
Take any $(y,m) \in V$. 
Then $m \ge n$ and $y \in S_m \subseteq S_n$, so $r_n(y) = y$.
By definition of $V$, this implies $y \in \operatorname{int}_{S_n}(\uparrow_{S_n} a) \subseteq \uparrow_{S_n} a$, hence $a \le_P y$. Therefore $(y,m) \in \uparrow_Z z$, and so $V \subseteq \uparrow_Z z$.
It follows that
$(x,k) \in V 
\subseteq \operatorname{int}_Z(\uparrow_Z z) \subseteq 
\uparrow_Z z \subseteq W$.
Therefore $Z$ is a $c$-space. 

Finally,
$S_\infty \times \{\infty\} = \bigcap_{n\in\mathbb{N}} \big(Z \cap (P \times \ua n)\big)$
is a $G_\delta$ subspace of $Z$ and is homeomorphic to $S_\infty$. Hence $S_\infty$ is domain-complete.
\end{proof}

We now apply Lemma 
\ref{countable intersection domain-complete} to the lattice of Scott closed subsets of a continuous dcpo. Recall that, for a continuous dcpo $D$, the poset $\Gamma(D)$ of Scott closed subsets of $D$, ordered by inclusion, is itself a continuous dcpo, and its Scott topology coincides with the lower Vietoris topology \cite{CON03, Schalk1993}. 
This classical result provides the order-theoretic framework for the following theorem.

\begin{thm}
\label{thm:domain-preservation}
If $X$ is domain-complete, then 
$\mathcal{C}(X)$ is domain-complete.
\end{thm}

\begin{proof}
Since $X$ is domain-complete, we may identify $X$ with a $G_\delta$ subspace of a continuous dcpo $D$ equipped with its Scott topology.
Fix a decreasing sequence
$D =U_0\supseteq U_1\supseteq U_2\supseteq\cdots$ of Scott-open subsets of $D$
such that
$X=\bigcap_{n \in \mathbb{N}}U_n$.

Let $P=\Gamma (D)$ denote the lattice of Scott-closed subsets of
$D$. By the classical Hoare powerdomain theorem, $P$ is a continuous dcpo and 
its Scott topology coincides with the lower Vietoris topology. 
Define
$r_n:P\rightarrow P$ by $r_n(F)=\Cl_D(F\cap U_n)$.

For every Scott-open subset $V$ of $D$, we have
$r_n^{-1}(\Diamond V)=\Diamond(U_n\cap V)$.
Thus each $r_n$ is continuous 
 with respect to the lower Vietoris topology, and hence Scott-continuous on $P$. 
As $U_0=D$, we have
$r_0(F)=\operatorname{cl}_D(F\cap D)
=\operatorname{cl}_D(F)=F$
for every $F\in P$.
Hence $r_0=\operatorname{id}_P$.
Because every $F\in P$ is Scott closed and $F\cap U_n\subseteq F$, we have $r_n(F)\subseteq F$ for every $F\in P$. Thus 
$r_n \leq \operatorname{id}_P$.
Since $r_n(r_n(F)) = \operatorname{cl}_D\big(\operatorname{cl}_D(F \cap U_n) \cap U_n\big) = \operatorname{cl}_D(F \cap U_n) = r_n(F)$, each $r_n$ is idempotent.
Moreover, for $n \leq m$, the inclusion $U_m \subseteq U_n$ yields
$r_n(r_m(F)) = \operatorname{cl}_D\big(\operatorname{cl}_D(F \cap U_m) \cap U_n\big) = \operatorname{cl}_D(F \cap U_m) = r_m(F)$,
and
$r_m(r_n(F)) =
\operatorname{cl}_D\big(\operatorname{cl}_D(F \cap U_n) \cap U_m\big)
=\operatorname{cl}_D (F \cap U_m) 
= r_m(F)$.
By Lemma \ref{countable intersection domain-complete}, the intersection
$S_\infty=
\bigcap_{n \in \mathbb{N}}
\operatorname{Fix}(r_n)$
is domain-complete.

It remains to identify $S_\infty$ with the image of $\mathcal{C} (X)$. 
By Lemma~\ref{lem:closure-embedding}, the map
$j_X:\mathcal{C}(X) \rightarrow 
\Gamma(D)$, $A \mapsto \Cl_D(A)$
is a topological embedding, and
$j_{U_n}[\mathcal{C} (U_n)]=
\{F \in \Gamma(D):F=
\Cl_D(F\cap U_n) \}=\operatorname{Fix}(r_n)$.
The Scott space of a continuous dcpo is locally compact and sober,
so $\Sigma D$ is LCS-complete and hence completely Baire \cite[Corollary 10.4]{LCScomplete2019}. 
By Lemma \ref{lem:baire-image}, 
$j_X[\cC(X)]=\bigcap_{n\in \mathbb{N}} \operatorname{Fix}(r_n)=S_\infty$.
Since $j_X$ is a homeomorphism from $\mathcal{C}(X)$ onto $S_\infty$, and $S_\infty$ is domain-complete, it follows that $\mathcal{C}(X)$ is domain-complete.
\end{proof}

As in Section 3, the Hoare power space is an open subspace of 
$\mathcal{C}(X)$ with respect to the lower Vietoris topology. Since domain-completeness is preserved under open subspaces, Theorem \ref{thm:domain-preservation} immediately yields the following corollary.

\begin{cor}
If $X$ is domain-complete, then $\cC(X) 
\setminus \{ \varnothing \} $  equipped with the lower Vietoris topology is domain-complete.    
\end{cor}

\section{Concluding remarks}
The key technical tool in this manuscript is Lemma 3.1, which allows us to represent an LCS-complete space as a $G_\delta$
  subspace in the product topology. We can introduce the notion of a quasidomain-complete space and, by an argument similar to that in this manuscript, show that it is closed under the extended Hoare power space construction. We are interested in exploring applications of these results in future work.
\vskip 3mm

\noindent{\bf Statement on AI use}
\vskip 3mm
This work used AI assistance as follows. 
 We use ChatGPT to help us find the proof of Lemma 3.1 and Theorem 3.2. Later we realize that the similar argument can be applied to domain-complete spaces since sober c-spaces are exactly continuous domain endowed with Scott topology.
 AI tools also assisted with language editing and presentation throughout the paper. The authors take full responsibility for all AI-assisted content.



\vskip 3mm

\bibliographystyle{plain}
\bibliography{LCS}

\end{document}